\documentclass[twoside,12pt]{article} 
\usepackage[margin=1.0in]{geometry}

\usepackage{amssymb,amsmath,amsthm}
\usepackage{mathtools}
\usepackage{tasks}
\usepackage{bm,lscape}
\usepackage{bbm}
\usepackage{mathrsfs,dsfont}
\usepackage{wasysym}
\RequirePackage[
    colorlinks=true,
    linkcolor=blue,
    urlcolor=blue,
    citecolor=blue]{hyperref}
\RequirePackage[numbers]{natbib}
\usepackage[utf8]{inputenc}
\usepackage[english]{babel}
\usepackage{algorithm}
\usepackage{algpseudocode}

\usepackage{graphicx}
\usepackage{color}
\usepackage{rotating}
\usepackage{authblk}
\usepackage{appendix}

\allowdisplaybreaks

\newcommand{\dR}{\mathbb{R}}

\newcommand{\dP}{\mathbb{P}}
\newcommand{\cB}{\mathcal{B}}
\newcommand{\cM}{\mathcal{M}}
\newcommand{\cF}{\mathcal{F}}
\newcommand{\cP}{\mathcal{P}}
\newcommand{\cL}{\mathcal{L}}

\newcommand{\cH}{\mathcal{H}}

\newcommand{\dE}{\mathbb{E}}
\newcommand{\rI}{\mathrm{I}}

\allowdisplaybreaks

\newcommand{\cN}{\mathcal{N}}

\newcommand{\dL}{\mathbb{L}}

\newtheorem{thm}{Theorem}[section]

\newtheorem{remark}[thm]{Remark}

\newtheorem{theorem}[thm]{Theorem}
\newtheorem{lemma}[thm]{Lemma}
\newcommand{\rP}{\mathrm{P}}
\newcommand{\rD}{\mathrm{D}}
\newcommand{\demend}{\qed}

\providecommand{\keywords}[1]
{
  \small	
  \textbf{\textit{Keywords:}} #1
}

\begin{document}

\title{Asymptotics of the largest block in the Ewens-Pitman model}

% \author{
% Emanuele Dolera\\
% \texttt{emanuele.dolera@unipv.it}\\
% Department of Mathematics\\ 
% University of Pavia, Italy\\
% \and
% Stefano Favaro\\
% \texttt{stefano.favaro@unito.it}\\
% Department of Economics and Statistics\\ 
% University of Torino and Collegio Carlo Alberto, Italy\\
% \and
% Stefano Peluchetti\\
% \texttt{speluchetti@cogent.co.jp}\\
% Cogent Labs, Tokyo, Japan
% }

\author[1]{Bernard Bercu\thanks{bernard.bercu@math.u-bordeaux.fr}}
\author[2]{Stefano Favaro\thanks{stefano.favaro@unito.it}}
\author[3]{Lucile Laulin\thanks{lucile.laulin@math.cnrs.fr}}
\affil[1]{\small{Institut de Math\'ematiques de Bordeaux, Universit\'e de Bordeaux, France}}
\affil[2]{\small{Department of Economics and Statistics, University of Torino and Collegio Carlo Alberto, Italy}}
\affil[3]{\small{Modal'X, Universit\'e Paris Nanterre, Nanterre, France.}}

\maketitle

\begin{abstract}
We study the size $L_n$ of the largest block in the Ewens--Pitman partition of $\{1,\ldots,n\}$ with parameters $\alpha\in[0,1)$ and $\theta>-\alpha$. We give a new martingale proof that $L_n/n$ converges almost surely to a strictly positive random variable $L_{\alpha,\theta}$, without invoking the Kingman's representation of the exchangeable Ewens--Pitman partition. We also prove that, almost surely, the largest block is unique for all sufficiently large $n$. The same martingale approach yields a Gaussian fluctuation for $\sqrt{n}(L_n/n-L_{\alpha,\theta})$, with a centered Gaussian mixture as the limiting law and $L_{\alpha,\theta}(1-L_{\alpha,\theta})$ as the mixing variance.
\end{abstract}


%%%%%%%%%%%%%%%%%%%%%%%%%%%%%%%%
%%%%%%%%%%%%%%%%%%%%%%%%%%%%%%%%
%%%%%%%%%%%%%%%%%%%%%%%%%%%%%%%%
%%%%%%%%%%%%%%%%%%%%%%%%%%%%%%%%
\section{Introduction}\label{S-I}

The Ewens-Pitman (EP) model refers to a probability distribution for exchangeable random partitions, introduced by \cite{Pit(95)} as a generalization of the celebrated Ewens model in population genetics \cite{Ewe(72)}. For $n\in\mathbb{N}$, consider a random partition of the set $[n]=\{1,\ldots,n\}$ into a total number of $K_{n}$ blocks consisting of blocks $K_{r,n}$ of size $r=1,\ldots,n$, such that 
\begin{displaymath}
n=\sum_{r=1}^{n}rK_{r,n} \hspace{1cm} \text{and} \hspace{1cm} K_{n}=\sum_{r=1}^{n}K_{r,n}.
\end{displaymath}
For two parameters $\alpha\in[0,1)$ and $\theta>-\alpha$, the EP model assigns to the random vector $(K_{1,n},\ldots,K_{n,n})$ the probability distribution 
\begin{equation}\label{EPP}
\dP\big((K_{1,n},\ldots,K_{n,n})=(k_{1},\ldots,k_{n})\big)=n!\frac{\left(\frac{\theta}{\alpha}\right)^{(k)}}{(\theta)^{(n)}}\prod_{i=1}^{n}\left(\frac{\alpha(1-\alpha)^{(i-1)}}{i!}\right)^{k_{i}}\frac{1}{k_{i}!},
\end{equation}
where $k=k_1+\cdots+k_n$ and for any $a\in \dR$, $(a)^{(n)}$ stands for the rising factorial of $a$ of order $n$, that is $(a)^{(n)}=a(a+1)\cdots(a+n-1)$. The Ewens model is a special case of \eqref{EPP} with  $\alpha=0$ and $\theta>0$. We refer to \cite[Chapters 3,\,4]{Pit(06)} for a detailed account on the EP model.

\subsection{Asymptotics of block counts and ranked block sizes}
Over the past two decades, the large-$n$ asymptotic behavior of the block counts of the EP model has attracted sustained research interest. In the Ewens model, \cite[Theorem 2.3]{Kor(73)} shows that
\begin{equation}\label{ASCVGKNE}
\lim_{n\rightarrow+\infty}\frac{K_{n}}{\log n}=\theta\qquad\text{a.s.}
\end{equation}
and
\begin{equation}
\label{CLTKNE}
\frac{K_{n}-\theta\log n}{\sqrt{\log n}} 
\underset{n\rightarrow+\infty}{\overset{\cL}{\longrightarrow}}
\sqrt{\theta}\,\mathcal{N}(0,1),
\end{equation}
where $\cN(0,1)$ stands for the standard Gaussian distribution, see also \cite[Chapter 3]{Pit(06)}. Further, from \cite[Theorem 1]{Arr(92)} and  \cite[Theorem 4.17]{Arr(03)},
\begin{equation}\label{DISTCVGKRNE}
(K_{1,n},\,K_{2,n},\ldots)\underset{n\rightarrow+\infty}{\overset{\cL}{\longrightarrow}}(Z_{1},\,Z_{2},\ldots),
\end{equation}
where the random variables $Z_{r}$ are independent with Poisson $\cP(\theta/r)$ distribution.
Results similar to \eqref{ASCVGKNE}, \eqref{CLTKNE} and \eqref{DISTCVGKRNE} hold for the EP model. In particular, \cite[Theorem 3.8]{Pit(06)} shows that
\begin{equation}\label{ASCVGKNEP}
\lim_{n\rightarrow+\infty}\frac{K_{n}}{n^{\alpha}}=S_{\alpha,\theta}\qquad\text{a.s.}
\end{equation}
where $S_{\alpha,\theta}$ is a strictly positive and almost surely  finite random variable with generalized Mittag-Leffler $\mathrm{ML}(\alpha, \theta)$ distribution.
In addition \cite[Theorem 2.3]{Ber(24)},
\begin{equation}
\label{FLUCKNEP}
\frac{K_{n}-n^\alpha S_{\alpha,\theta}}{\sqrt{K_n}} 
\underset{n\rightarrow+\infty}{\overset{\cL}{\longrightarrow}}
\mathcal{N}(0,1).
\end{equation}
Further, from \cite[Lemma 3.11]{Pit(06)}
\begin{equation}\label{ASCVGKRNEP}
\lim_{n\rightarrow+\infty}\frac{1}{n^\alpha} (K_{1,n},\,K_{2,n},\ldots)=p_{\alpha} S_{\alpha,\theta}\qquad\text{a.s.},
\end{equation}
where $p_{\alpha}=(p_{\alpha}(1),p_{\alpha}(2),\ldots)$ stands for the Sibuya distribution given, for all $r\geq 1$, by
\begin{equation*}
p_{\alpha}(r)=\frac{\alpha(1-\alpha)^{(r-1)}}{r!}.
\end{equation*}
An alternative proof of \eqref{ASCVGKNEP} and \eqref{ASCVGKRNEP} relying on a martingale approach can be found in \cite{Ber(24), Ber(26)}.
\par
The large-$n$ asymptotic behavior of ranked block sizes has also received attention. Let $(L_{1,n},L_{2,n},\ldots)$ denote the block sizes of the EP model arranged in nonincreasing order such that $L_{k,n}=0$ for $k>K_n$. For the Ewens model, it follows from Kingman's theorem \cite[Page~276]{Kin(77)} that
\begin{equation}\label{DISTCVGLRNE}
\frac{1}{n} (L_{1,n},\,L_{2,n},\ldots)\underset{n\rightarrow+\infty}{\overset{\cL}{\longrightarrow}} \cL_{\theta},
\end{equation}
where the limiting random vector of size-ordered blocks $\cL_{\theta}=(L_{1},\,L_{2},\ldots)$ has a Poisson-Dirichlet $\rP\rD(\theta)$ distribution, see also \cite[Corollary 4.27]{Arr(03)}. A result similar to \eqref{DISTCVGLRNE} has been established for the EP model using the Kingman's representation for exchangeable random partitions \cite{Kin(78b)}. In particular, \cite[Equation~2 and Proposition 9]{Pit(95)} shows that
\begin{equation}\label{DISTCVGLRNEP}
\frac{1}{n} (L_{1,n},\,L_{2,n},\ldots)\underset{n\rightarrow+\infty}{\overset{\cL}{\longrightarrow}}\cL_{\alpha, \theta},
\end{equation}
where $\cL_{\alpha, \theta}=(L_{1},\,L_{2},\ldots)$ has a Poisson-Dirichlet $\rP\rD(\alpha, \theta)$ distribution, see also \cite[Theorem 3.13]{Pit(06)}. We refer the reader to \cite{Pit(97)} for a detailed treatment of the Poisson-Dirichlet distribution. Compared with the extensive literature on block counts, much less is known about the asymptotic behavior of ranked block sizes beyond the distributional limits in \eqref{DISTCVGLRNE} and \eqref{DISTCVGLRNEP}.

\subsection{Our contributions}

We  study the asymptotic behavior of $L_n=L_{1,n}$, the size of the largest block in the EP model. By tracking its growth through martingales, we give a new proof of the almost sure convergence of $L_n/n$. Our approach does not rely on Kingman's representation of the exchangeable EP random partition used in the original proofs \cite{Kin(77),Pit(95)}. We also show that $K_{L_n,n}$, the number of blocks of size $L_n$, converges a.s. to one, which means that there is only a single largest block for $n$ large enough. Our first main result is as follows.

\begin{theorem}\label{T-ASCVGLN}
We have the almost sure convergence
\begin{equation}
\label{ASCVGLN1} 
\lim_{n\rightarrow+\infty}\frac{L_{n}}{n}=L_{\alpha, \theta} \qquad\text{a.s.}
\end{equation}
where $L_{\alpha, \theta}$ is a strictly positive random variable. In addition,
\begin{equation}
\label{ASCVGLN2} 
\lim_{n\rightarrow+\infty}K_{L_n,n}=1 \qquad\text{a.s.}
\end{equation}
\end{theorem}

The martingale approach underlying the proof of Theorem~\ref{T-ASCVGLN} also yields a Gaussian fluctuations for $L_n/n$ around its limit $L_{\alpha,\theta}$. Our second
main result is as follows.

\begin{theorem}\label{T-CLTL}
We have the Gaussian fluctuation
\begin{equation}
\label{CLTL}
\sqrt{n}\left(\frac{L_{n}}{n}-L_{\alpha, \theta}\right) 
\underset{n\rightarrow+\infty}{\overset{\cL}{\longrightarrow}}
\sqrt{L^\prime_{\alpha, \theta}(1-L^\prime_{\alpha, \theta})} \,\mathcal{N}(0,1),
\end{equation}
where $L^\prime_{\alpha, \theta}$ is a random variable independent of the $\cN(0,1)$ random variable and sharing the same distribution as $L_{\alpha, \theta}$.
\end{theorem}

\subsection{Organization of the paper}

In Section~\ref{sec2}, we recall the sequential construction of the EP model and propose a useful recursion for $L_n$. Sections~\ref{sec3} and~\ref{sec4} are devoted to the proofs of Theorem~\ref{T-ASCVGLN} and Theorem~\ref{T-CLTL}, respectively. Some directions for future research are provided in Section~\ref{sec5}.

%%%%%%%%%%%%%%%%%%%%%%%%%%%%%%%%
%%%%%%%%%%%%%%%%%%%%%%%%%%%%%%%%
%%%%%%%%%%%%%%%%%%%%%%%%%%%%%%%%
%%%%%%%%%%%%%%%%%%%%%%%%%%%%%%%%

\section{Sequential construction of the Ewens-Pitman model}\label{sec2}
The EP model admits several constructions, the most famous one being the
sequential construction given through the Chinese restaurant process \cite{Pit(95),Pit(06)}, in which a new customer is placed at a new table or joins an existing one. We have from \cite[Proposition 9]{Pit(95)} that $K_1=1$ and for all $n\geq 1$,
\begin{equation}
\label{DEFKN}
K_{n+1} = K_n + \xi_{n+1},
\end{equation}
where the conditional distribution of $\xi_{n+1}$ given $\cF_n=\sigma(K_1, \ldots,K_n)$ is the Bernoulli $\cB(p_n)$ distribution with parameter
\begin{displaymath}
p_n=\frac{\alpha K_n+ \theta}{n+\theta}
\end{displaymath}
where $p_n$ is the conditional probability given $K_n$ that customer $n\!+\!1$ starts a new table.
Moreover, let $\mathcal{F}_{1,n}=\sigma(K_1, \ldots,K_n,K_{1,1},\ldots,K_{1,n})$ and denote, for all $r\geq2$, $\mathcal{F}_{r,n}=\mathcal{F}_{1,n}\cup\mathcal{G}_{2,n}\cup\cdots\cup\mathcal{G}_{r,n}$ where $\mathcal{G}_{r,n}=\sigma(K_{r,1},\ldots,K_{r,n})$. As shown in \cite{Ber(24)}, we have for all $r \geq 2$ and for all $n \geq 1$,
\begin{equation}\label{DEFKRN}
K_{r,n+1}=K_{r,n}+\xi_{r,n+1},
\end{equation}
where the conditional distribution of $\xi_{r,n+1}$ given $\mathcal{F}_{r,n}$ is such that
\begin{displaymath}
   \dP(\xi_{r,n+1}=k\,|\,\mathcal{F}_{r,n})=\left \{ \begin{array}{ccc}
    {p_{r,n}}  & \text{ if } & \ \ k=1 \vspace{1ex}\\
    {q_{r,n}}  & \text{ if } & \ \ k=-1 \vspace{1ex}\\
     {1-p_{r,n}-q_{r,n}} & \text{ if }  & \ \ k=0,
   \end{array}  \right.
\end{displaymath}
with 
\begin{displaymath}
p_{r,n}=\frac{(r-1-\alpha)K_{r-1,n}}{n+\theta}\qquad \text{and}\qquad q_{r,n}=\frac{(r-\alpha)K_{r,n}}{n+\theta},
\end{displaymath}
One can observe that decomposition \eqref{DEFKRN} also holds for $r=1$ by taking $p_{1,n}=p_n$. 
Hereafter, let $\mathcal{F}_{L_n,n}=\mathcal{F}_{1,n}\cup\mathcal{G}_{2,n}\cup\cdots\cup\mathcal{G}_{L_n,n}$ where $\mathcal{G}_{L_n,n}=\sigma(L_{n}, K_{L_n,1},\ldots,K_{L_n,n})$.
It follows from \eqref{DEFKRN} that $L_1=1$ and for all $n\geq 1$,
\begin{equation}\label{DEFLN}
L_{n+1} = L_n + \varepsilon_{n+1},
\end{equation}
where the conditional distribution of $\varepsilon_{n+1}$ given $\cF_{L_n,n}$ is the Bernoulli $\cB(q_{L_n,n})$ distribution with parameter
\begin{equation}
\label{DEFPIN}
q_{L_n,n}=\left(\frac{L_n - \alpha}{n + \theta}\right)K_{L_n,n}.
\end{equation} 
%%%%%%%%%%%%%%%%%%%%%%%%%%%%%%%%
%%%%%%%%%%%%%%%%%%%%%%%%%%%%%%%%
%%%%%%%%%%%%%%%%%%%%%%%%%%%%%%%%
%%%%%%%%%%%%%%%%%%%%%%%%%%%%%%%%

\section{Proof of Theorem \ref{T-ASCVGLN}}\label{sec3}

\subsection{Almost sure convergence of the number of largest blocks}

First of all, we focus our attention on the proof of the almost sure convergence \eqref{ASCVGLN2}. The proof is divided into four 
lemmas related to P\'olya's urns \cite{Pol(30)}. Denote by $\Lambda_n$ the size of the first block in the EP model at time $n$
and $\cL_n=\sigma(\Lambda_1, \ldots,\Lambda_n)$.

\begin{lemma}\label{L-FB1}
We have the almost sure convergence
\begin{equation}
\label{ASCVGFB1}
\lim_{n\rightarrow+\infty}\frac{\Lambda_{n}}{n}=N_{\alpha, \theta} \qquad\text{a.s.}
\end{equation}
where $N_{\alpha, \theta}$ has a $\text{Beta}(1-\alpha, \alpha + \theta)$ distribution.
\end{lemma}

\begin{proof}
We have from the sequential construction of the EP model \cite{Pit(95),Pit(06)} that $\Lambda_1=1$ and for all $n \geq 1$,
\begin{equation}\label{DEFLAMBDAN}
\Lambda_{n+1} = \Lambda_n + \zeta_{n+1},
\end{equation}
where the conditional distribution of $\zeta_{n+1}$ given $\cL_n$ is the Bernoulli  $\cB(N_{n})$ distribution with 
\begin{displaymath}
N_{n}=\frac{\Lambda_n - \alpha}{n + \theta}.
\end{displaymath}
It follows from \eqref{DEFLAMBDAN} that for all $n\geq 1$,
\begin{displaymath}
\dE[N_{n+1} \mid \cL_n]= \frac{\Lambda_n - \alpha +\dE[\zeta_{n+1}  \mid \cL_n]}{n+1+\theta}  =\frac{(n+\theta)N_n +N_n}{n+1+\theta}=N_n \qquad \text{a.s.}
\end{displaymath}
Hence, $(N_n)$ is a martingale bounded in $\dL^1$ since for all $n\geq 1$, $0<N_n<1$. Therefore, we deduce from Doob's martingale convergence theorem \cite[Theorem 2.5]{Hal(80)} that $(N_n)$ 
converges a.s. to an integrable random variable $N_{\alpha,\theta}$. It only remains to identify the distribution of $N_{\alpha,\theta}$. For all $n \geq 1$, denote $X_n=\Lambda_n - \alpha$ and
$Y_n=n+\theta -X_n$. We have from \eqref{DEFLAMBDAN} that for all $n \geq 1$, $X_{n+1}=X_n+1$ with probability
$X_n/(X_n+Y_n)$, while otherwise $Y_{n+1}=Y_n+1$ with probability
$Y_n/(X_n+Y_n)$. Hence, $(X_n,Y_n)$ is a two-colour P\'olya's urn scheme with initial masses
$X_1=1-\alpha$ and $Y_1=\alpha + \theta$. Finally, the classical P\'olya's urn limit theorem  \cite{Jan(20), Pol(30)}
allows us to conclude that $N_{\alpha, \theta}$ has a $\text{Beta}(1-\alpha, \alpha + \theta)$ distribution.
\end{proof}

Hereafter, for all $k \geq 1$, denote by $\tau_k= \inf \{ n \geq 1, K_n=k \}$ the creation time of the $k^\text{th}$ block in the EP model and let $\Lambda_{k,n}$ be its size at time $n$, with $\Lambda_n=\Lambda_{1,n}$.
It follows from \eqref{ASCVGKNE} and \eqref{ASCVGKNEP} that $K_n$ goes to infinity a.s. It implies that
for all $k \geq 1$, $\tau_k$ is finite a.s. Moreover, we clearly have $\tau_1=1$, $\Lambda_{k,\tau_k}=1$, $K_{\tau_k}=k$, and for all $n \geq 1$,
\begin{equation}\label{SUMLAMBDANK}
n=\sum_{k=1}^{n} \Lambda_{k,n} \hspace{1cm} \text{and} \hspace{1cm} K_{n}=\sum_{k=1}^{n}\rI_{\{\Lambda_{k,n} \geq 1\}},
\end{equation}
with the usual convention $\Lambda_{k,n}=0$ as soon as $k > K_n$.
Furthermore, denote by $\cH_n = \sigma(\Lambda_{k,\ell}, \, 1 \leq k \leq \ell, \, 1 \leq \ell \leq n)$ 
the $\sigma$-algebra generated by the sizes of the blocks up to time $n$. One can observe from \eqref{SUMLAMBDANK} that $\cF_n \subset \cH_n$ with $\cF_n \neq \cH_n$.

\begin{lemma}\label{L-FBKL}
For every $k \geq 1$, we have the almost sure convergence
\begin{equation}\label{ASCVGFBK}
\lim_{n\rightarrow+\infty}\frac{\Lambda_{k,n}}{n}=N_{k,\alpha, \theta} \qquad\text{a.s.}
\end{equation}
where, conditionally on $\cH_{\tau_k}$, $N_{k,\alpha, \theta}$ has a $\text{Beta}(1-\alpha, \tau_k + \theta -1+ \alpha )$ distribution.
More generally, for every  $1 \leq k<\ell$,
\begin{equation}\label{ASCVGFBKL}
\lim_{n\rightarrow+\infty}\frac{1}{n}\bigl(\Lambda_{k,n}, \Lambda_{\ell,n}\big) =\big(N_{k,\alpha, \theta}, N_{\ell,\alpha, \theta}\big) \qquad\text{a.s.}
\end{equation}
Finally, conditionally on $\cH_{\tau_\ell}$, the triplet $\big(N_{k,\alpha, \theta}, N_{\ell,\alpha, \theta}, 1-N_{k,\alpha, \theta}-N_{\ell,\alpha, \theta} \big)$ has 
a Dirichlet distribution
$$\text{Dir}(\Lambda_{k, \tau_\ell}-\alpha, 1-\alpha, \tau_\ell + \theta - \Lambda_{k, \tau_\ell}-1 + 2\alpha ).$$ 
\end{lemma}

\begin{remark}\label{R-SEPARATION}
For every  $1 \leq k<\ell$, $N_{k,\alpha, \theta}\neq N_{\ell,\alpha, \theta}$ a.s. Hence, we deduce from Lemma \ref{L-FBKL} the separation phenomenon
\begin{equation}\label{SEPARATION}
\lim_{n\rightarrow+\infty} \Big| \Lambda_{k,n}- \Lambda_{\ell,n} \Big|=+\infty \qquad \text{a.s.}
\end{equation}
\end{remark}

\begin{proof}
We shall only prove the almost sure convergence \eqref{ASCVGFBKL} since it clearly implies \eqref{ASCVGFBK}. Assume that
$1 \leq k<\ell$. We have $\Lambda_{\ell,\tau_\ell}=1$ and for all $n \geq \tau_\ell$,
\begin{equation}
\label{DEFLAMBDANKL}
  \left \{ \begin{array}{c}
    \Lambda_{k,n+1} = \Lambda_{k,n} + \zeta_{k,n+1}, \vspace{1ex}\\
   \Lambda_{\ell,n+1} = \Lambda_{\ell,n} + \zeta_{\ell,n+1}
   \end{array}  \right.
\end{equation}
where the conditional distributions of $\zeta_{k,n+1}$ and $\zeta_{\ell ,n+1}$ given $\cH_n$ are respectively the Bernoulli 
$\cB(N_{k,n})$ and $\cB(N_{\ell,n})$ distributions with
\begin{equation*}
N_{k,n}=\frac{\Lambda_{k,n} - \alpha}{n + \theta} \qquad \text{and} \qquad N_{\ell,n}=\frac{\Lambda_{\ell,n} - \alpha}{n + \theta}.
\end{equation*} 
For all $n \geq 1$, denote
\begin{displaymath}
\cN_n=\begin{pmatrix}
N_{k,n}\\
N_{\ell,n}
\end{pmatrix}.
\end{displaymath}
As in the proof of Lemma \ref{L-FB1}, we deduce from \eqref{DEFLAMBDANKL} that for all $n \geq \tau_\ell$,
\begin{align*}
\dE[\cN_{n+1} \mid \cH_n]
 & = 
\frac{1}{n+1+\theta} \begin{pmatrix}
 \dE[\Lambda_{k,n+1} - \alpha \mid \cH_n] \\
 \dE[\Lambda_{\ell,n+1} - \alpha \mid \cH_n]
 \end{pmatrix}
 = 
  \frac{1}{n+1+\theta}  \begin{pmatrix}
  \Lambda_{k,n} - \alpha +
 \dE[\zeta_{k,n+1} \mid \cH_n] \\
 \Lambda_{\ell,n} - \alpha +
 \dE[ \zeta_{\ell,n+1} \mid \cH_n]
 \end{pmatrix}
%    \qquad\text{a.s.} 
    \notag \\
  & = 
  \frac{1}{n+1+\theta}  \begin{pmatrix}
  (n+\theta) N_{k,n} + N_{k,n} \\
  (n+\theta) N_{\ell,n} + N_{\ell,n}
 \end{pmatrix}
=\cN_n
  \qquad \text{a.s.}
\end{align*}
Consequently, $(\cN_n)$ is a two-dimensional martingale bounded in $\dL^1$ since for all $n\geq \tau_\ell$, $||\cN_n||^2 \leq 2$.
Hence, it follows from Doob's martingale convergence theorem \cite[Theorem 2.5]{Hal(80)} that $(\cN_n)$ 
converges a.s. to an integrable random variable $\cN_{\alpha,\theta}$, which immediately leads to \eqref{ASCVGFBKL}.
Hereafter, for all $n \geq \tau_\ell$, denote $X_n=\Lambda_{k,n} - \alpha$, $Y_n=\Lambda_{\ell,n} - \alpha$ and
$Z_n=n+\theta -X_n-Y_n$. As in the proof of Lemma \ref{L-FB1}, $(X_n,Y_n,Z_n)$ is a three-colour P\'olya's urn scheme with initial masses
$X_{\tau_{\ell}} =\Lambda_{k,\tau_{\ell}}-\alpha$ and $Y_{\tau_{\ell}}=1-\alpha$ and
$Z_{\tau_\ell} = \tau_\ell + \theta -\Lambda_{k,\tau_\ell}-1+2\alpha$. Finally, we deduce from \cite[Convergence (1.4)]{Jan(20)}
that the triplet $\big(N_{k,\alpha, \theta}, N_{\ell,\alpha, \theta}, 1-N_{k,\alpha, \theta}-N_{\ell,\alpha, \theta} \big)$ has 
a $\text{Dir}(X_{\tau_{\ell}}, Y_{\tau_{\ell}}, Z_{\tau_{\ell}})$ distribution, which completes the proof of Lemma \ref{L-FBKL}. 
\end{proof}

\begin{lemma}\label{L-LIMSUMPROP}
We have
\begin{equation}
\label{SUMNK}
\sum_{k=1}^\infty N_{k,\alpha, \theta}=1 \qquad \text{a.s.} 
\end{equation}
\end{lemma}

\begin{proof}
It follows from \eqref{ASCVGKNE} and \eqref{ASCVGKNEP} that $K_n$ tends to infinity almost surely as $n$ goes to infinity. In addition, as $\tau_k= \inf \{ n \geq 1, K_n=k \}$, we have $\{ \tau_k \leq n \}=\{K_n \geq k \}$. Denote 
\begin{equation}
\label{DEFS}
S=\sum_{k=1}^\infty N_{k,\alpha, \theta}.
\vspace{-1ex}
\end{equation}
On the one hand, we obtain from \eqref{SUMLAMBDANK} and the almost sure convergence \eqref{ASCVGFBK} together with Fatou's lemma that $S \leq 1$ a.s. On the other hand, we already saw in the proof of Lemma \ref{L-FBKL} that for all $n \geq \tau_k$, $\dE[ N_{k,n+1} | \cH_n]=N_{k,n}$ a.s. Hence, we deduce from the law of total expectation that for all $n \geq \tau_k$, 
$\dE[N_{k,\alpha, \theta} | \cH_n]=N_{k,n}$ a.s. Consequently, for all $k \geq 1$, 
$\dE[N_{k,\alpha, \theta} \rI_{\{ \tau_k \leq n \}}]=\dE[ N_{k,n}\rI_{\{ \tau_k \leq n \}}]$ which implies via \eqref{DEFS} that
\begin{equation}
\label{MINES}
\dE[S] \geq \sum_{k \geq 1} \dE[N_{k,\alpha, \theta} \rI_{\{ K_n \geq k \}}]=
\sum_{k \geq 1} \dE[N_{k,n} \rI_{\{ K_n \geq k \}}].
\vspace{-1ex}
\end{equation}
However, it follows from Tonelli's theorem and identity \eqref{SUMLAMBDANK} that
\begin{equation}
\label{TONELLI}
\sum_{k \geq 1} \dE[N_{k,n} \rI_{\{ K_n \geq k \}}]= \dE \left[\sum_{k=1}^{K_n} N_{k,n} \right]
=\frac{\dE [n - \alpha K_n]}{n + \theta}.
\end{equation}
Furthermore, it is well-known \cite{Ber(24), Pit(06)} that for $\alpha=0$ and $\theta>0$,
\begin{displaymath}
\lim_{n\rightarrow+\infty}\frac{\dE[K_{n}]}{\log n}=\theta,
\vspace{-1ex}
\end{displaymath}
while for $\alpha\in]0,1[$ and $\theta>-\alpha$,
\begin{equation*}
\lim_{n\rightarrow+\infty}\frac{\dE[K_{n}]}{n^{\alpha}}=\frac{\Gamma(\theta+1)}{\alpha \Gamma(\alpha+\theta) }.
\end{equation*}
Therefore, we obtain that
\begin{equation}
\label{LOWERBS}
\lim_{n\rightarrow+\infty} \frac{\dE [n - \alpha K_n]}{n + \theta}=1.
\end{equation}
Hence, we deduce from \eqref{MINES} and \eqref{TONELLI} that $\dE[S] \geq 1$, 
leading to \eqref{SUMNK} as $S \leq 1$ a.s.
\end{proof}

\begin{lemma}\label{L-UNIQUENESS}
There exists a finite random variable $M$ such that, for \(n\) large enough
\begin{displaymath}
L_n = \max_{1 \leq k \leq M}  \Lambda_{k,n} \qquad \text{a.s.}
\end{displaymath}
Consequently, the largest block is eventually unique almost surely.
\end{lemma}%
\begin{proof}
Using the definition that $L_n = \max_{1 \leq k \leq K_n} \Lambda_{k,n}$, it follows from \eqref{SUMLAMBDANK} 
and \eqref{ASCVGFBK} that for any fixed $M \geq 1$,
\begin{displaymath}
\limsup_{n\to+\infty} \frac{1}{n} \Bigl( \max_{M < k \leq K_n} \Lambda_{k,n} \Bigr) \leq \sum_{k>M} N_{k,\alpha,\theta} = 1 - \sum_{k=1}^M N_{k,\alpha,\theta} \qquad \text{a.s.}
\end{displaymath}
Moreover, we already saw from Lemma \ref{L-FB1} that $N_{\alpha,\theta} = N_{1,\alpha,\theta} > 0$ a.s. Hereafter, let $M$ be the random threshold defined by
\begin{equation*}
  M = \inf\Big\{ m \geq 1, \, \text{such that} \, 1 - \sum_{k=1}^{m} N_{k,\alpha,\theta} < N_{1,\alpha,\theta} \Big\}.
\end{equation*}
We deduce from \eqref{SUMNK} that $M$ is almost surely finite. It follows from Lemma \ref{L-FB1} that for $n$ large enough and depending on $M$,
\[
\max_{M < k \leq K_n} \Lambda_{k,n} < \Lambda_{1,n} \leq \max_{1 \leq k \leq M} \Lambda_{k,n} \qquad \text{a.s.}
\]
Thus, the maximum is eventually reached on the set $\{1,\dots,M\}$, i.e. for blocks among the $M$ first created blocks. Finally, since $M$ is almost surely finite and, by Remark \ref{R-SEPARATION}, the values $\Lambda_{1,n}, \dots, \Lambda_{M,n}$ are pairwise distinct for $n$ large enough, we can conclude that the maximum is reached by a single and unique block, which means that $K_{L_n,n} = 1$ eventually almost surely.
\end{proof}

%%%%%%%%%%%%%%%%%%%%%%%%%%%%%%%%
%%%%%%%%%%%%%%%%%%%%%%%%%%%%%%%%
%%%%%%%%%%%%%%%%%%%%%%%%%%%%%%%%
%%%%%%%%%%%%%%%%%%%%%%%%%%%%%%%%

\subsection{A martingale construction for the largest block} 
We obtain from the decompostion \eqref{DEFLN} that for all $n \geq 1$,
\begin{equation}
\label{CELN}
\dE[L_{n+1}\mid \cF_{L_n,n}] = \dE[L_{n} + \varepsilon_{n+1}\mid \cF_{L_n,n}]=L_{n}+q_{L_n,n} 
= \alpha_n L_n - \beta_n \qquad \text{a.s.}
\end{equation}
where
\begin{equation*}
\alpha_n = 1 + \frac{K_{L_n,n}}{n+\theta} \qquad \text{and}\qquad
\beta_n = \frac{\alpha K_{L_n,n}}{n + \theta}. 
\end{equation*}
Let $(a_n)$ be the sequence of random variables defined by $a_1=1$ and for all $n \geq 2$,
\begin{equation}
\label{DEFAN}
a_n = \prod_{k=1}^{n-1} \alpha_k^{-1}=\prod_{k=1}^{n-1} \left(1 + \frac{K_{L_k,k}}{k+\theta}\right)^{-1}.
\end{equation}
Furthermore, denote by $(M_n)$ the sequence of random variables defined, for all $n \geq 1$, by
\begin{equation}
\label{DEFMN}
M_n= a_n L_n +D_n \qquad \text{where}\qquad D_n = \sum_{k=1}^{n-1} a_{k+1}\beta_k.
\end{equation}
We deduce from \eqref{CELN} and the elementary identity $\alpha_n a_{n+1}=a_n$ that for all $n \geq 1$
\begin{align*}
\dE[M_{n+1}\mid \cF_{L_n,n}] &= a_{n+1}\dE[L_{n+1}\mid \cF_{L_n,n}] + D_{n+1} \qquad \text{a.s.} \\
&= a_{n+1}(\alpha_n L_n - \beta_n) + D_{n+1} \qquad \text{a.s.} \\
&= a_n L_n + D_n = M_n \qquad \text{a.s.}
\end{align*}
It means that $(M_n)$ is a martingale. Its predictable quadratic variation $\langle M \rangle_n$ is given by
\begin{align}
\langle M \rangle_n & = \sum_{k=1}^{n-1}\dE[(M_{k+1}-M_k)^2\mid \cF_{L_k,k}] \qquad \text{a.s} \notag \\
&= \sum_{k=1}^{n-1} a_{k+1}^2 \dE[(L_{k+1} - \dE[L_{k+1}\mid \cF_{L_k,k}])^2\mid \cF_{L_k,k}] \qquad \text{a.s} \notag \\
& = \sum_{k=1}^{n-1} a_{k+1}^2 \dE[(\varepsilon_{k+1} - \dE[\varepsilon_{k+1}\mid \cF_{L_k,k}])^2\mid \cF_{L_k,k}] \qquad \text{a.s} \notag \\
& = \sum_{k=1}^{n-1} a_{k+1}^2  q_{L_k,k} (1 - q_{L_k,k}) \qquad \text{a.s}
\label{IPMN}
\end{align}
Hereafter, it is necessary to study the asymptotic behavior of the sequence $(a_n)$.
We claim that there exists a positive random variable $A_{\alpha, \theta}$ bounded by $1$ a.s. and such that
\begin{equation}
\label{ASAN}
  a_n = \frac{A_{\alpha, \theta}}{n}\left(1-\frac{\theta}{n}+O\left(\frac{1}{n^2}\right)\right) \qquad\text{a.s.}
\end{equation}
Indeed, we have from \eqref{DEFAN} that for all $n \geq 2$,
\begin{equation}
   a_n = \prod_{k=1}^{n-1}\left(1+\frac{K_{L_k,k}}{k+\theta}\right)^{-1} = \prod_{k=1}^{n-1}\left(1+\frac{1}{k+\theta}\right)^{-1}P_n
    = \left(\frac{1+\theta}{n+\theta}\right)P_n
\label{DEVAN}
\end{equation} 
where
$$
P_n= \prod_{k=1}^{n-1}\left(1+\frac{K_{L_k,k}-1}{k+\theta+1}\right)^{-1}.
$$
It is well-known that for all $x\geq 0$, 
$$
 x - \frac{x^2}{2} \leq \log(1+x) \leq x.
$$
Hence, we deduce from \eqref{ASCVGLN2} that $\log(P_n)$ converges a.s. which implies that $P_n$ converges a.s. to a random variable $P_{\alpha, \theta}\in (0,1)$. Consequently, if we set $A_{\alpha, \theta}= (1+\theta)P_{\alpha, \theta}$, we obtain from \eqref{DEVAN} that
\begin{equation*}
  a_n = \left(\frac{1+\theta}{n+\theta}\right)\!\big(P_{\alpha, \theta}+o(1)\big) 
   = \left(\frac{A_{\alpha, \theta}}{n+\theta}\right)\!\big(1+o(1)\big) 
   = \frac{A_{\alpha, \theta}}{n}\!\left(\!1-\frac{\theta}{n}+O\left(\frac{1}{n^2}\!\right)\!\right)
\quad\text{a.s.}   
\end{equation*}

%%%%%%%%%%%%%%%%%%%%%%%%%%%%%%%%
%%%%%%%%%%%%%%%%%%%%%%%%%%%%%%%%
%%%%%%%%%%%%%%%%%%%%%%%%%%%%%%%%
%%%%%%%%%%%%%%%%%%%%%%%%%%%%%%%%

\subsection{Almost sure convergence of the size of the largest block}
We now proceed to the proof of Theorem \ref{T-ASCVGLN}. Since $0<q_{L_n,n}<1$, it follows from \eqref{IPMN} and \eqref{ASAN} that
$\langle M \rangle_n$ grows a.s. to a finite random variable.  
Therefore, we deduce from Doob's martingale convergence theorem %\cite[Corollary 2.2]{Hal(80)} 
that $(M_n)$ converges a.s. to a finite random variable $M_{\alpha,\theta}$.
Hereafter, as $M_n= a_nL_n +D_n$, we only need to show that $D_n$ converges a.s. toward a finite random variable $D_{\alpha, \theta}$. In fact, remember from \eqref{DEFMN} that 
\begin{equation}
\label{DEFDN}
  D_n = \sum_{k=1}^{n-1}a_{k+1}\beta_k
  \qquad\text{where}\qquad
  \beta_n= \frac{\alpha K_{L_n,n}}{n+\theta}.
\end{equation}  
Then, we immediately obtain from \eqref{ASCVGLN2} and \eqref{ASAN} that
\begin{equation}
\label{DEVDN}
 \lim_{n\to\infty} D_n = D_{\alpha, \theta} \qquad\text{a.s.}
\end{equation}
where the random variable $D_{\alpha, \theta}$ is finite and $D_{\alpha, \theta}=0$ if $\alpha=0$. Finally,  \eqref{ASAN} and \eqref{DEVDN} imply that
\begin{equation*}
  \lim_{n\to\infty} \frac{L_n}{n} = L_{\alpha,\theta} \qquad\text{a.s.}
\end{equation*}
with $L_{\alpha,\theta}=(M_{\alpha,\theta}-D_{\alpha, \theta})/A_{\alpha, \theta}$, which completes the proof of Theorem \ref{T-ASCVGLN}.
\demend

%%%%%%%%%%%%%%%%%%%%%%%%%%%%%%%%
%%%%%%%%%%%%%%%%%%%%%%%%%%%%%%%%
%%%%%%%%%%%%%%%%%%%%%%%%%%%%%%%%
%%%%%%%%%%%%%%%%%%%%%%%%%%%%%%%%

\section{Proof of Theorem \ref{T-CLTL}} \label{sec4}

The proof of Theorem \ref{T-CLTL} relies on the second part of 
\cite[Theorem 1 and Corollaries 1 and 2]{Hey(77)}. For all $n\geq 1$, 
denote $\Delta M_{n+1}=M_{n+1}-M_n$,
\begin{equation*}
V_n = \sum_{k=n}^\infty \dE[\Delta M_{k+1}^2\mid \cF_{L_k,k}] 
\qquad \text{and} \qquad
v_n=\sum_{k=n}^\infty \dE[\Delta M_{k+1}^2].
\end{equation*}
On the one hand, it follows from \eqref{ASCVGLN1}, \eqref{ASCVGLN2} and \eqref{DEFPIN}
that
\begin{equation*}
\lim_{n\to\infty} q_{L_n,n} = L_{\alpha,\theta} \qquad\text{a.s.}
\end{equation*}
Consequently, we obtain from \eqref{IPMN} and \eqref{ASAN} that
\begin{equation}
\label{FLUC1}
\lim_{n\to\infty} n V_n  
= \lim_{n\to\infty} n \sum_{k=n}^\infty  a_{k+1}^2 q_{L_k,k} (1 - q_{L_k,k})
= A_{\alpha, \theta}^2 L_{\alpha,\theta}(1-L_{\alpha,\theta}) \qquad\text{a.s.}
\end{equation}
On the other hand, one can observe that the two random variables $A_{\alpha, \theta}$ and $L_{\alpha,\theta}$ are bounded by $1$.
Then, we deduce from the dominated convergence theorem that
\begin{equation}
\label{FLUC2}
\lim_{n\to\infty} n v_n  
= \lim_{n\to\infty} n \sum_{k=n}^\infty \dE[a_{k+1}^2q_{L_k,k} (1 - q_{L_k,k})]
= \dE[A_{\alpha, \theta}^2 L_{\alpha,\theta}(1-L_{\alpha,\theta})].
\end{equation}
Moreover, we claim that for any $\zeta >0$,
\begin{equation}
\label{FLUC3}
\lim_{n\to\infty} \frac{1}{v_n}\sum_{k=n}^\infty\dE\big[\Delta M_k^2 \rI_{\big\{|\Delta M_k| > \zeta \sqrt{v_n}\big\}} \big]= 0.
\end{equation}
As a matter of fact, we clearly have for any $\zeta >0$,
\begin{align}
\frac{1}{v_n}\sum_{k=n}^\infty\dE\big[\Delta M_k^2 \rI_{\big\{|\Delta M_k| > \zeta \sqrt{v_n}\big\}} \big]
& \le \frac{1}{\zeta^2 v_n^2} \sum_{k=n}^\infty \dE[\Delta M_k^4] \notag\\
& \le \frac{1}{\zeta^2 v_n^2} \sum_{k=n}^\infty \dE[a_{k+1}^4 q_{L_k,k} (1 - q_{L_k,k})(q_{L_k,k}^3+(1-q_{L_k,k})^3)] \notag\\
& \le \frac{1}{12 \zeta^2 v_n^2} \sum_{k=n}^\infty \dE[a_{k+1}^4].
\label{PRFLUC1}
\end{align}
However, it is well-known that
$$
\lim_{n\to\infty} n^3 \sum_{k=n}^\infty \frac{1}{k^4}=\frac{1}{3}.
$$
Hence, it follows once again from the dominated convergence theorem that
\begin{equation}
\label{PRFLUC2}
\lim_{n\to\infty} n^3 \sum_{k=n}^\infty \dE[a_{k+1}^4]=\frac{\dE[A_{\alpha, \theta}^4]}{3}.
\end{equation}
Consequently, \eqref{FLUC2} together with \eqref{PRFLUC1} and \eqref{PRFLUC2} clearly lead to \eqref{FLUC3}. Furthermore, let $(\cM_n)$ be the martingale defined, for all $n\geq 2$, by
\begin{equation*}
\cM_{n} = \sum_{k=1}^{n-1} \frac{1}{v_k}\Big(\Delta M_{k+1}^2 - \dE[\Delta M_{k+1}^2 \mid \cF_{L_k,k}]\Big).
\end{equation*}
Its predictable quadratic variation satisfies
\begin{align*}
\langle \cM \rangle_n 
& = \sum_{k=1}^{n-1} \frac{1}{v_k^2} \Big( \dE[\Delta M_{k+1}^4 \mid \cF_{L_k,k}] - \dE^2[\Delta M_{k+1}^2 \mid \cF_{L_k,k}] \Big) \qquad\text{a.s.}\\
& \le \sum_{k=1}^{n-1} \frac{1}{v_k^2} \dE[\Delta M_{k+1}^4 \mid \cF_{L_k,k}] \qquad\text{a.s.}\\
& \le \sum_{k=1}^n \frac{1}{v_k^2} \dE[a_{k+1}^4 \mid \cF_{L_k,k}] \qquad\text{a.s.},
\end{align*}
Therefore, we obtain from \eqref{FLUC2} that
\begin{equation}
\label{PRFLUC3}
\sup_{n} \dE[ \langle \cM \rangle_n ]\leq \sum_{k=1}^\infty \frac{\dE[a_{k+1}^4]}{v_k^2}<\infty.
\end{equation}
Consequently, we deduce from \eqref{PRFLUC3} that $(\cM_n)$ is bounded in $\dL^2$ which means that $(\cM_n)$ converges a.s. and in $\dL^2$ to a square integrable random variable.
Hence, all the conditions of \cite[Theorem 1 and Corollaries 1 and 2]{Hey(77)} are satisfied, which allows us to conclude to the Gaussian fluctuations
 \begin{equation}
\label{FLUC4}
\frac{M_n-M_{\alpha, \theta}}{\sqrt{V_n}} {\overset{\cal S}{\longrightarrow}} \cN(0,1)
\end{equation}
where ${\overset{\cal S}{\longrightarrow}}$ stands for stable convergence
see \cite[Chapter 3]{Hal(80)}. Since $M_n=a_n L_n +D_n$ and $M_{\alpha, \theta}=A_{\alpha, \theta}L_{\alpha, \theta} +D_{\alpha, \theta}$, it follows from \eqref{FLUC1} that convergence \eqref{FLUC4} can be rewritten as
\begin{equation}
\label{FLUC5} 
\frac{\sqrt{n}}{A_{\alpha, \theta}\sqrt{L_{\alpha, \theta}(1-L_{\alpha, \theta})}}  \Big(a_n L_n - A_{\alpha, \theta}L_{\alpha, \theta} +D_n - D_{\alpha, \theta}\Big) %+\frac{\sqrt{n}}{A_{\alpha, \theta}\sqrt{L_{\alpha, \theta}(1-L_{\alpha, \theta})}}  \big(D_n - D_{\alpha, \theta}\big)
\;  {\overset{\cal S}{\longrightarrow}}\; \cN(0,1).
\end{equation} 
Our purpose is now to show that the term related to $D_n - D_{\alpha, \theta}$  in \eqref{FLUC5}, plays a negligible role.
Indeed, we have from \eqref{ASCVGLN2}, \eqref{ASAN} and \eqref{DEFDN} that
\begin{equation*}
\lim_{n\to\infty} n \big(D_n - D_{\alpha, \theta}\big)  
= \lim_{n\to\infty} n \sum_{k=n}^\infty  a_{k+1}\beta_k
= \alpha A_{\alpha, \theta} \qquad\text{a.s.}
\end{equation*}
which ensures that
\begin{equation}
\label{FLUC6}
\lim_{n\to\infty} \sqrt{n} \big(D_n - D_{\alpha, \theta}\big)  
= 0  \qquad\text{a.s.}
\end{equation}
Therefore, we find from \eqref{FLUC5} and \eqref{FLUC6} that
\begin{equation}
\label{FLUC7} 
\frac{\sqrt{n}}{A_{\alpha, \theta}\sqrt{L_{\alpha, \theta}(1-L_{\alpha, \theta})}}  \Big(a_n L_n - A_{\alpha, \theta}L_{\alpha, \theta}\Big)   
\;{\overset{\cal S}{\longrightarrow}}\; \cN(0,1).
\end{equation}
Moreover, we have from from \eqref{ASAN},
\begin{align} 
\sqrt{n}(a_n L_n - L_{\alpha, \theta}) &= \sqrt{n}\left(\frac{A_{\alpha, \theta}}{n}L_n-A_{\alpha, \theta}L_{\alpha, \theta}\right) + o\left(\frac{1}{\sqrt{n}}\right) \notag \\
&= \frac{A_{\alpha, \theta}}{\sqrt{n}}\Big(L_n-nL_{\alpha, \theta}\Big) + o\left(\frac{1}{\sqrt{n}}\right). 
\label{FLUC8}
\end{align} 
Finally, the Gaussian fluctuation \eqref{CLTL} follows from \eqref{FLUC8} together with the stable convergence \eqref{FLUC7},  and this completes the proof of Theorem \ref{T-CLTL}. \demend

%%%%%%%%%%%%%%%%%%%%%%%%%%%%%%%%
%%%%%%%%%%%%%%%%%%%%%%%%%%%%%%%%
%%%%%%%%%%%%%%%%%%%%%%%%%%%%%%%%
%%%%%%%%%%%%%%%%%%%%%%%%%%%%%%%%

\section{Concluding remarks}\label{sec5}

Our results suggest two directions for future research. The first is to study the largest block in non-exchangeable variants of the EP model, such as those recently introduced in  \cite{CDF25}. Our martingale proofs track the sequential growth of the blocks through their conditional growth probabilities, without invoking Kingman's representation of the exchangeable EP model. This suggests that a similar argument could be investigated for models in which the conditional growth probabilities can still be analyzed in the absence of exchangeability. Of particular interest is the microclustering model for entity resolution of \cite{BerFav25}. In this model, $\theta=\lambda n$ for some $\lambda>0$, and $L_n/n$ converges to zero in probability. Here, $L_n$ is the largest number of records attributed to a single entity. A natural question is therefore at what rate $L_n$ grows with the size of the database and whether, after suitable centering and scaling, its fluctuations admit a Gaussian limit.

A second direction is to develop a posterior counterpart of our results under the EP model for Bayesian nonparametric inference for species sampling problems \cite{BFN26}. Given an initial sample of $n$ individuals drawn from a population comprising different species, the quantity of interest is the posterior predictive distribution of $L_{n+m}/(n+m)$, the relative abundance of the most frequent species in the enlarged sample obtained by drawing $m$ additional individuals from the same population. This relative abundance is the Berger--Parker dominance index \cite{BP70}. Its exact distribution is difficult to evaluate because the most abundant species in the enlarged sample could be any of the species observed in the initial sample or one appearing for the first time among the additional observations. Conditional limit theorems as $m$ goes to infinity with $n$ fixed could 
yield predictive intervals for the dominance index.

% \section*{Statement on AI use}
% This text should match verbatim the statement on AI use made in EJMS.

\section*{Statement on AI use}
An artificial intelligence tool was used during the exploratory phase of Section 3.1 to suggest a proof strategy based on P\'olya urns for the uniqueness of the largest block.
The authors subsequently simplified this approach and independently developped, proved, and wrote every single result in the manuscript, including the proofs of Lemmas \ref{L-FB1} to \ref{L-UNIQUENESS}, as well as the entire final text. All mathematical arguments were thoroughly verified by the authors, who take full responsibility for the content of the paper.

%%%%%%%%%%%%%%%%%%%%%%%%%%%%%%%%
%%%%%%%%%%%%%%%%%%%%%%%%%%%%%%%%
%%%%%%%%%%%%%%%%%%%%%%%%%%%%%%%%
%%%%%%%%%%%%%%%%%%%%%%%%%%%%%%%%

\section*{Acknowledgement}

We warmly thank Delphin Sénizergues for valuable comments and insights on this manuscript.

%%%%%%%%%%%%%%%%%%%%%%%%%%%%%%%%
%%%%%%%%%%%%%%%%%%%%%%%%%%%%%%%%
%%%%%%%%%%%%%%%%%%%%%%%%%%%%%%%%
%%%%%%%%%%%%%%%%%%%%%%%%%%%%%%%%

\end{document}